\documentclass[11pt]{article}
\usepackage[T1]{fontenc}
\usepackage{lmodern,microtype}
\usepackage[margin=1in]{geometry}
\usepackage{amsmath,amssymb,amsthm,mathtools}
\usepackage[colorlinks=true,linkcolor=blue,citecolor=blue,urlcolor=blue]{hyperref}
\newtheorem{theorem}{Theorem}
\newtheorem{lemma}[theorem]{Lemma}
\newtheorem{proposition}[theorem]{Proposition}

\theoremstyle{remark}
\newtheorem{remark}[theorem]{Remark}
\newcommand{\E}{\mathbb E}
\newcommand{\Prob}{\mathbb P}
\newcommand{\R}{\mathbb R}
\newcommand{\Var}{\operatorname{Var}}
\newcommand{\Cov}{\operatorname{Cov}}
\newcommand{\dto}{\xrightarrow{\mathrm d}}
\newcommand{\norm}[1]{\left\lVert #1\right\rVert}
\newcommand{\Ac}{\widetilde A_n}
\title{A Central Limit Theorem for the Number of Steps in the Robinson-Schensted Algorithm}
\author{Jason Fulman, University of Southern California, fulman@usc.edu}
\date{December 9, 2026}
\begin{document}
\maketitle
\vspace{-2em}
\begin{abstract}
We prove central limit theorems for the sum of the hook lengths and for
$\sum_i(i-1)\lambda_i$ under Plancherel measure. The latter quantity can
be interpreted as the number of steps in the Robinson-Schensted algorithm and so
we confirm a conjecture of Romik. The proof combines Kerov's central limit theorem
with a Poincar\'e inequality for the Plancherel down-up chain.
\end{abstract}

\section{Introduction and statement of the main results} 

The Robinson-Schensted algorithm is one of the most celebrated algorithms in algebraic combinatorics, and one can consult
Sagan~\cite{Sa} for a wonderful exposition. It is easy to see that the number of (bumping) steps in the Robinson-Schensted
algorithm is $\sum_i(i-1)\lambda_i$, where $\lambda_i$ is the ith part of the partition corresponding to the permutation $\pi$.
So the number of steps of the Robinson-Schensted algorithm for a uniform permutation has the same distribution as
$\sum_i(i-1)\lambda_i$ where $\lambda$ is chosen from the Plancherel measure on partitions. In 2005, Romik~\cite{Ro}
used this, together with work on Plancherel measure, to show that as $n \rightarrow \infty$, the expected number of steps
in the Robinson-Schensted algorithm is
\[ (1+o(1)) \frac{128}{27 \pi^2} n^{3/2}.\] More terms in this expansion were computed in~\cite{Sch}. In the concluding remarks of his paper, Romik suggested that the distribution of the number of steps should be asymptotically normal. We confirm Romik's prediction. 
Along the way, we also prove a central limit theorem for the sum of the hooklengths of a Plancherel distributed partition.
This too seems to be a new result, and the mean had been studied earlier in~\cite{HX} and~\cite{Sch}.

Let us now introduce some notation (see also~\cite{Mac}). For a partition $\lambda\vdash n$, write $d_\lambda$ for the dimension of the
corresponding irreducible representation of $S_n$. Throughout, we denote the Plancherel measure on partitions of $n$ by
\[
 \Prob_n(\lambda)=\frac{d_\lambda^2}{n!}.
\]
The parts $\lambda_1\ge\lambda_2\ge\cdots$ are the row lengths, and $\lambda'$
denotes the conjugate partition. Let $h(x)$ be the hooklength of the box $x$ of $\lambda$ (this is one more than the number
of boxes to the right of $x$ plus the number of boxes below $x$). Define
\[
 H_n=\sum_{x\in\lambda}h(x),\qquad
 W_n=\sum_{i\ge1}(i-1)\lambda_i,\qquad
 C_n=\sum_{(i,j)\in\lambda}(j-i).
\]
Thus $W_n$ is the statistic often denoted $n(\lambda)$.

There is a known relation between these quantities (see also~\cite{Sch}). Indeed, from page 11 of~\cite{Mac},
\[ H_n=W_n(\lambda)+W_n(\lambda')+n \] and \[ C_n=W_n(\lambda')-W_n(\lambda).\] Subtracting gives that
\[ W_n = \frac{H_n-C_n-n}{2}.\] So to study $W_n$, we have to get our hands on the joint distribution of $H_n$ and
$C_n$. The central limit theorem for $C_n$ goes back to Kerov (see the exposition in~\cite{IO}) and we reproved this
with an error term (using Stein's method) in~\cite{F1}. 

Now we state our main result. Letting $\zeta$ denote the Riemann zeta function, set
\begin{equation}\label{eq:constants}
 c=\frac{256}{27\pi^2},\qquad
 v=\frac{1701\zeta(3)-1966}{81\pi^4},\qquad
 t=\frac18+\frac v4.
\end{equation}
Numerically, $c=0.960674926386610\ldots$,
$v=0.009974325987096\ldots$, and $t=0.127493581496774\ldots$.
We let $\dto$ denote convergence in distribution.

\begin{theorem}\label{thm:main}
As $n\to\infty$,
\begin{align}
 \frac{H_n-c n^{3/2}}{n}&\dto N(0,v),\label{eq:hookclt}\\
 \frac{W_n-\frac c2 n^{3/2}+\frac n2}{n}&\dto N(0,t).
 \label{eq:bclt}
\end{align}
Furthermore,
\[
 \Var(H_n)\sim v n^2,\qquad \Var(W_n)\sim t n^2.
\]
More precisely, the following joint convergence holds, with convergence of
covariance matrices:
\begin{equation}\label{eq:joint}
 \left(\frac{H_n-\E H_n}{n},\frac{C_n}{n}\right)
 \dto \left(Z_H,\frac{\xi_2}{\sqrt2}\right),
\end{equation}
where $Z_H\sim N(0,v)$ and $\xi_2\sim N(0,1)$ are independent.
\end{theorem}

The proof uses two external asymptotic inputs: the Plancherel limit-shape and
polynomial fluctuation theorems, in the normalization of
Ivanov--Olshanski~\cite{IO}, and Schachinger's mean estimate~\cite{Sch}.
The approximation and remainder estimates needed to apply these inputs are
proved below.

\section{Profiles and the down-up chain}

Regard $\lambda$ as a union $D_\lambda$ of unit boxes, the box $(i,j)$ being
$[i-1,i]\times[j-1,j]$ in coordinates $(r,s)$. In coordinates
$x=s-r$, $y=s+r$, its outer boundary is the graph of a function
$\omega_\lambda$, equal to $|x|$ outside a compact interval. Put
\[
 w_n(x)=n^{-1/2}\omega_\lambda(\sqrt n\,x).
\]
The well known Plancherel limit profile (see for instance~\cite{IO}) is
\begin{equation}\label{eq:Omega}
 \Omega(x)=
 \begin{cases}
 \displaystyle\frac2\pi\left(x\arcsin\frac x2+\sqrt{4-x^2}\right),&|x|\le2,\\
 |x|,&|x|\ge2.
 \end{cases}
\end{equation}
The limit-shape theorem states that
$\norm{w_n-\Omega}_\infty\to0$ in probability.
Define
\begin{equation}\label{eq:A}
 \Delta_n(x)=\frac{\sqrt n}{2}\bigl(w_n(x)-\Omega(x)\bigr),\qquad
 A_n(f)=\int_{\R}f(x)\Delta_n(x)\,dx,\qquad
 \Ac(f)=A_n(f)-\E A_n(f).
\end{equation}

As mentioned in the introduction, equation~\eqref{eq:algebra} in the following
lemma is known. It gives useful exact identities.

\begin{lemma}[Exact identities]\label{lem:geometry}
For every $\lambda\vdash n$,
\begin{align}
 H_n&=n+W_n(\lambda)+W_n(\lambda'),&
 C_n&=W_n(\lambda')-W_n(\lambda),\label{eq:algebra}\\
 H_n&=\frac{n^{3/2}}4\int_{\R}(w_n(x)^2-x^2)\,dx,&
 \frac{C_n}{n}&=A_n(x).\label{eq:geometry}
\end{align}
If
\begin{equation}\label{eq:R}
 R_n=\frac{\sqrt n}{4}\int_{\R}(w_n-\Omega)^2\,dx,
\end{equation}
then
\begin{equation}\label{eq:centeredH}
 \frac{H_n-\E H_n}{n}=\Ac(\Omega)+R_n-\E R_n.
\end{equation}
\end{lemma}

\begin{proof}
Summing arms and legs gives
$H_n=n+\sum_i\binom{\lambda_i}{2}+\sum_j\binom{\lambda'_j}{2}$.
Here $\sum_i\binom{\lambda_i}{2}=W_n(\lambda')$, proving the first
identity in~\eqref{eq:algebra}; summing contents proves the second
(the content of a box $(i,j)$ is $j-i$).
In particular, $H_n=\sum_{(i,j)\in\lambda}(i+j-1)$.
Integrating the linear functions $r+s$ and $s-r$ over each box therefore gives
\[
 H_n=\iint_{D_\lambda}(r+s)\,dr\,ds
     =\frac14\int_{\R}(\omega_\lambda(x)^2-x^2)\,dx,
 \quad
 C_n=\frac12\int_{\R}x(\omega_\lambda(x)-|x|)\,dx.
\]
Rescaling, and using the evenness of $\Omega$, proves~\eqref{eq:geometry}.
Expanding $w_n^2$ about $\Omega^2$ and subtracting expectations yields
\eqref{eq:centeredH}.
\end{proof}

For background on the Plancherel down-up chain used in the next lemma, see ~\cite{Ful}.
For background on the Poincar\'e inequality in the next lemma, see Lemma 13.7 and Remarks
13.8 and 13.9 of~\cite{LP}.

\begin{lemma}[Poincar\'e inequality]\label{lem:gap}
Let $(\lambda,\rho)$ be a stationary step of the Plancherel down-up chain
on partitions of $n\ge2$. For every real function $F$ on these partitions,
\begin{equation}\label{eq:poincare}
 \Var(F)\le\frac n4\E\bigl(F(\lambda)-F(\rho)\bigr)^2.
\end{equation}
Moreover, for the normalized profiles of $\lambda$ and $\rho$,
\begin{equation}\label{eq:onebox}
 \int_{\R}|w_\lambda-w_\rho|\,dx\le\frac4n.
\end{equation}
\end{lemma}

\begin{proof}
The chain removes $\lambda\to\mu$ with probability $d_\mu/d_\lambda$
and adds $\mu\to\rho$ with probability $d_\rho/(n d_\mu)$. Thus the
down-up chain has transition probabilities
\[
 K(\lambda,\rho)=\frac{d_\rho}{n d_\lambda}
 \#\{\mu\vdash n-1:\mu\nearrow\lambda,\ \mu\nearrow\rho\},
\]
and detailed balance with $\Prob_n$ is immediate. For a conjugacy class
$\kappa$ of $S_n$, the function
$\chi^\lambda(\kappa)/d_\lambda$ is an eigenfunction with eigenvalue
$m_1(\kappa)/n$ where $m_1(\kappa)$ is the number of fixed
points of $\kappa$. Indeed, the branching rule and
$\operatorname{Ind}\operatorname{Res}V_\lambda
 \cong V_\lambda\otimes\mathbb C^n$
show that applying $K$ multiplies this function by the number of fixed
points in $\kappa$, divided by $n$. Character orthogonality makes these
functions a basis. The largest nonconstant eigenvalue is $(n-2)/n$, so
the spectral gap is $2/n$; see also~\cite[Corollary 5.2]{Ful}. The usual reversible-chain
Poincar\'e inequality gives~\eqref{eq:poincare}.

A transition removes at most one box and adds at most one box. The
symmetric difference of the normalized diagrams has area at most $2/n$.
The change to $(x,y)$ coordinates doubles area, proving~\eqref{eq:onebox}.
\end{proof}

The following lemma will be used later and gives a uniform variance bound.

\begin{lemma}\label{lem:bound}
For every bounded measurable $f:\R\to\R$,
\begin{equation}\label{eq:uniformvar}
 \Var(A_n(f))\le\norm f_\infty^2.
\end{equation}
\end{lemma}
\begin{proof}
By~\eqref{eq:A} and~\eqref{eq:onebox},
\[
 |A_n(f)(\lambda)-A_n(f)(\rho)|
 \le\frac{\sqrt n}{2}\norm f_\infty\frac4n
 =\frac{2\norm f_\infty}{\sqrt n}.
\]
Apply~\eqref{eq:poincare}.
\end{proof}

\section{Continuous tests and the quadratic remainder}

Let $\xi_2,\xi_3,\ldots$ be independent standard normal variables. For
continuous $f$ on $[-2,2]$, define
\begin{equation}\label{eq:G}
 G(f)=\frac1\pi\sum_{k\ge2}\frac{\xi_k}{\sqrt k}
 \int_{-2}^2f(x)\sin\!\left(k\arccos(x/2)\right)\,dx.
\end{equation}
The series converges in $L^2$. In fact, Bessel's inequality, applied to
$2f(2\cos\theta)\sin\theta$, gives
\begin{equation}\label{eq:Gbound}
 \E G(f)^2\le\frac12\norm f_{\infty,[-2,2]}^2.
\end{equation}
Kerov's theorem~\cite[Theorem 7.1 and its proof]{IO} says that for polynomial tests,
$A_n(f)$ converges jointly, in distribution and in moments, to $G(f)$.
The next result is an extension.

\begin{lemma}\label{lem:extension}
For continuous functions $f_1,\ldots,f_m$ of at most polynomial growth,
\[
 (\Ac(f_1),\ldots,\Ac(f_m))\dto(G(f_1),\ldots,G(f_m)),
\]
with convergence of covariance matrices.
\end{lemma}

\begin{proof}
First consider one function $f$. Fix $A>e$ and $\varepsilon>0$, and choose
a polynomial $p$ such that $|f-p|\le\varepsilon$ on $[-A,A]$. Extend
$(f-p)|_{[-A,A]}$ continuously to a bounded function $g$ on $\R$ with
$\norm g_\infty\le\varepsilon$, for example by constant extensions at
both endpoints. Then $r=f-p-g$ vanishes on $[-A,A]$ and has at most
polynomial growth.

We claim that $\norm{A_n(r)}_2\to0$. The support of $\Delta_n$ lies in
$[-A,A]$ unless $\max(\lambda_1,\lambda'_1)>A\sqrt n$. As explained
in~\cite{Sa}, if $\lambda$ is the partition corresponding to a permutation $\pi$
in the Robinson-Schensted algorithm, then $\lambda_1$ is the length of the
longest increasing subsequence of $\pi$. Now $\lambda_1 \geq k$ means that
some $k$ symbols of $\pi$ form an increasing subsequence, so a union bound
and the inequalities ${n \choose k} \leq n^k/k!$ and $k! \geq (k/e)^k$ give that
\[
 \Prob_n(\lambda_1\ge k)\le\frac{\binom nk}{k!}
 \le\left(\frac{e^2n}{k^2}\right)^k;
\]
the same bound holds for $\lambda'_1$. Thus the exceptional event has
probability $O(e^{-b_A\sqrt n})$ for some $b_A>0$.
Deterministically, the support of $\Delta_n$ lies in
$[-\max(\sqrt n,2),\max(\sqrt n,2)]$ and
$\norm{w_n-\Omega}_\infty\le2$ (as verified in the next proof).
Since $r$ has polynomial growth, $|A_n(r)|$ is bounded by a fixed power
of $n$. These facts prove the claim.

Lemma~\ref{lem:bound} now gives
\[
 \limsup_{n\to\infty}\norm{\Ac(f)-\Ac(p)}_2\le\varepsilon.
\]
On the Gaussian side,~\eqref{eq:Gbound} gives
$\norm{G(f)-G(p)}_2\le\varepsilon/\sqrt2$.
Kerov's polynomial theorem, followed by $\varepsilon\downarrow0$,
proves convergence in distribution and convergence of variances.
Apply this argument to linear combinations of $f_1,\ldots,f_m$;
Cram\'er--Wold and polarization prove the joint statement and covariance
convergence.
\end{proof}

\begin{lemma}\label{lem:remainder}
For $R_n$ defined in~\eqref{eq:R},
\[
 R_n-\E R_n\longrightarrow0\qquad\text{in }L^2.
\]
\end{lemma}

\begin{proof}
Put $S_\lambda=\norm{w_\lambda-\Omega}_\infty$.
Factoring the difference of two squares and using~\eqref{eq:onebox},
\[
 |R_n(\lambda)-R_n(\rho)|
 \le\frac{\sqrt n}{4}(S_\lambda+S_\rho)
       \int_{\R}|w_\lambda-w_\rho|\,dx
 \le\frac{S_\lambda+S_\rho}{\sqrt n}.
\]
The Poincar\'e inequality and stationarity imply
\[
 \Var(R_n)\le\frac14\E(S_\lambda+S_\rho)^2\le\E S_\lambda^2.
\]
By the limit-shape theorem, $S_\lambda\to0$ in probability. Also,
$w_\lambda(x)-|x|$ attains its maximum at $x=0$, where its value is
$2d(\lambda)/\sqrt n\le2$; here $d(\lambda)$ is the Durfee-square side
length. Since $0\le\Omega(x)-|x|\le4/\pi<2$, we have
$S_\lambda\le2$. Since $S_\lambda\to0$ in probability and
$0 \le S_\lambda\le2$, we have that  $\E S_\lambda^2\to0$.
\end{proof}

\begin{remark}
The preceding lemma concerns the \emph{centered} remainder. The proof does
not assert that $R_n\to0$, and no estimate for $\E R_n$ is needed.
\end{remark}

\section{The limiting covariance and the proofs}

\begin{lemma} \label{lem:fourier}
The Gaussian variables $G(\Omega)$ and $G(x)$ are independent, and
\begin{equation}\label{eq:explicitG}
 G(x)=\frac{\xi_2}{\sqrt2},\qquad
 G(\Omega)=\frac{128}{\pi^2}
 \sum_{\substack{k\ge3\\k\text{ odd}}}
 \frac{\xi_k}{k^{3/2}(k^2-4)^2}.
\end{equation}
In particular, $\Var(G(\Omega))=v$.
\end{lemma}

\begin{proof}
With $x=2\cos\theta$,
\[
 \int_{-2}^2x\sin(k\arccos(x/2))\,dx
 =2\int_0^\pi\sin(2\theta)\sin(k\theta)\,d\theta
 =\pi\,\boldsymbol1_{\{k=2\}}.
\]
This proves the formula for $G(x)$. Next,
\[
 \Omega(2\cos\theta)=\frac4\pi
 \left(\sin\theta+\left(\frac\pi2-\theta\right)\cos\theta\right).
\]
Evenness makes its coefficient zero for even $k$. For odd $k\ge3$,
elementary integration gives
\begin{align*}
 \int_{-2}^2\Omega(x)\sin(k\arccos(x/2))\,dx
 &=\frac8\pi\left(-\frac4{k(k^2-4)}
                  +\frac{4k}{(k^2-4)^2}\right)\\
 &=\frac{128}{\pi k(k^2-4)^2}.
\end{align*}
Substituting in~\eqref{eq:G} proves~\eqref{eq:explicitG} and independence.
Consequently,
\[
 \Var(G(\Omega))=\frac{16384}{\pi^4}
 \sum_{\substack{k\ge3\\k\text{ odd}}}\frac1{k^3(k^2-4)^4}.
\]
For completeness, the partial-fraction identity
\begin{align*}
 \frac{16384}{k^3(k^2-4)^4}
 ={}&\frac{64}{k}-\frac{32}{k-2}-\frac{32}{k+2}\\
 &+\frac{64}{k^3}-\frac{20}{(k-2)^3}-\frac{20}{(k+2)^3}\\
 &+29\left(\frac1{(k-2)^2}-\frac1{(k+2)^2}\right)\\
 &+8\left(\frac1{(k-2)^4}-\frac1{(k+2)^4}\right)
\end{align*}
may be summed over odd $k\ge3$, grouping the first line before summing.
The four lines contribute respectively
\[
 -\frac{64}{3},\qquad
 21\zeta(3)-\frac{1168}{27},\qquad
 \frac{290}{9},\qquad \frac{656}{81}.
\]
Their sum is $(1701\zeta(3)-1966)/81$, as required.
\end{proof}

\begin{proof}[Proof of Theorem~\ref{thm:main}]
By Lemmas~\ref{lem:geometry}, \ref{lem:extension}, and
\ref{lem:remainder},
\[
 \left(\frac{H_n-\E H_n}{n},\frac{C_n}{n}\right)
 \dto (G(\Omega),G(x)),
\]
with convergence of covariance matrices. In writing the second component
we used $\E C_n=0$, which follows from conjugation invariance.
Lemma~\ref{lem:fourier} proves~\eqref{eq:joint} and
$\Var(H_n)/n^2\to v$.

The exact identity $W_n=(H_n-C_n-n)/2$ then gives
\[
 \frac{W_n-\E W_n}{n}
 \dto\frac12G(\Omega)-\frac12G(x)\sim N(0,t),
 \qquad \frac{\Var(W_n)}{n^2}\longrightarrow t.
\]
It remains to replace expectations by the displayed deterministic centers.
Schachinger~\cite[Theorem 2.1]{Sch} gives, with
$\delta_n=\log n+2\gamma+12\log2$ and $\gamma$ denoting Euler's constant,
\begin{equation}\label{eq:meanH}
 \E H_n=c n^{3/2}
 +\frac{9\delta_n-77}{9\pi^2}\sqrt n
 +O(n^{-1/2}\log n).
\end{equation}
Indeed, his $X_n+Y_n$ equals $H_n-n$. Conjugation invariance and
\eqref{eq:algebra} give
\begin{equation}\label{eq:meanB}
 \E W_n=\frac c2 n^{3/2}-\frac n2
 +\frac{9\delta_n-77}{18\pi^2}\sqrt n
 +O(n^{-1/2}\log n).
\end{equation}
The errors relative to the centers in~\eqref{eq:hookclt} and
\eqref{eq:bclt} are $O(\sqrt n\log n)=o(n)$, so Slutsky's theorem
completes the proof.
\end{proof}

The next proposition records an exact variance identity.

\begin{proposition}\label{prop:exactvariance}
For every $n\ge1$,
\[
 \Var(W_n)=\frac14\left(\Var(H_n)+\binom n2\right).
\]
\end{proposition}
\begin{proof}
Conjugation fixes $H_n$ and negates $C_n$, so $\Cov(H_n,C_n)=0$.
The transposition character formula is
\[
 C_n=\binom n2\frac{\chi^\lambda((12))}{d_\lambda}.
\]
Column orthogonality of irreducible characters, together with
$\E C_n=0$, gives $\Var(C_n)=\binom n2$ for $n\ge2$; the identity is
also immediate for $n=1$. Now use $W_n=(H_n-C_n-n)/2$.
\end{proof}

\begin{remark} For $W_n$,  the term $-n/2$ cannot be omitted from a centered
normal limit. Equivalently,
\[
 \frac{W_n-\frac{128}{27\pi^2}n^{3/2}}n
 \dto N\!\left(-\frac12,t\right).
\]
\end{remark}

\section{Acknowledgements and AI Statement}

We were supported by Simons Foundation Grant 917224. ChatGPT 6.0 helped with some
calculations and with our exposition.

\end{document}